\documentclass[11pt]{amsart}
\usepackage{amsfonts}
\usepackage{amsmath}
\usepackage{amssymb}
\usepackage{makecell}
\usepackage{mathrsfs}
\usepackage[utf8]{inputenc}

\usepackage{amsthm,amsfonts,latexsym,epsfig,geometry}
\usepackage{hyperref,times}
\usepackage{amscd}
\usepackage{mathtools}
\usepackage{color}

\allowdisplaybreaks[1]
\newtheorem{theorem}{Theorem}[section]
\newtheorem{lemma}[theorem]{Lemma}

\newtheorem{corollary}[theorem]{Corollary}
\theoremstyle{definition}

\theoremstyle{remark}

\newtheorem{conj}[theorem]{Conjecture}
\numberwithin{equation}{section}
\usepackage{hyperref}
\hypersetup{
	colorlinks=true,
	linkcolor={blue}, urlcolor={blue},
	citecolor={red}, anchorcolor = {blue}}
\begin{document}
\title[ ]{On the Mex of $\ell-$tuple Partitions}
\author{ANAKHA V and CHIRANJIT RAY }
\address{Anakha V, National Institute of Technology Calicut, Kerala 673601, INDIA}
\curraddr{}
\email{anakha$\textunderscore$p240019ma@nitc.ac.in }
\address{Chiranjit Ray, National Institute of Technology Calicut, Kerala 673601, INDIA}
\curraddr{}
\email{chiranjitray@nitc.ac.in }
\date{\today}
\thanks{} 

\begin{abstract}

The minimal excludant (mex) of partitions has emerged as an active area of research, with the mex of various types of partition functions having been extensively investigated. In this work, we introduce the mex for \(\ell\)-tuple partitions and define \(\sigma\text{mex}_{\ell}(n)\) as the sum of the mex values over all \(\ell\)-tuple partitions of \(n\). We derive generating functions for \(\sigma\text{mex}_{\ell}(n)\), as well as for the sum of odd mex values, \(\sigma\text{mex}_{\ell}^{o}(n)\), and the sum of even mex values, \(\sigma\text{mex}_{\ell}^{e}(n)\). We establish several divisibility properties for these functions, including Ramanujan-type congruences modulo primes. Furthermore, we obtain an asymptotic formula for \(\sigma\text{mex}_{\ell}(n)\). Also, we define $\text{mex}_\ell^o(n)$ (resp., $\text{mex}_\ell^e(n)$) as the number of $\ell-$tuple partitions of $n$ with odd mex (resp., even mex), and investigate its arithmetic properties. In addition, we confirm one conjecture proposed by Lin and Liu in \cite{linliu}.

\end{abstract}
\maketitle
\section{Introduction and statement of results}
\label{intro}

A partition $\lambda$ of a positive integer $n$ is a non-increasing sequence of positive integers $(\lambda_1,\lambda_2,\hdots,\lambda_k)$ such that $n=\lambda_1+\lambda_2+\cdots+\lambda_k$. Each of the $\lambda_i$ is called a part. The weight of $\lambda$, denoted by $|\lambda|$ is the sum of its parts. Let the number of partitions of $n$ be denoted by $p(n)$. By convention, $p(0):=1$. The generating function for $p(n)$ is given by
 \begin{align*}
    \sum_{n=0}^{\infty}{p}(n)q^n=\prod_{n=1}^\infty\frac{1}{1-q^n}=\frac{1}{(q;q)_\infty}.
\end{align*}

Throughout this paper, we adopt the standard $q$-series notation for $q \in \mathbb{C}$ with $|q| < 1$, given by

\begin{equation*}
\begin{split}
    (a;q)_0&:= 1 \\
     (a;q)_n&:=   \prod_{k=0}^{n-1}(1-aq^k) \text{ for }n\geq 1 \text{ and }\\
    (a;q)_\infty&:=\prod_{k=0}^{\infty}(1-aq^k).
\end{split} 
\end{equation*}
Ramanujan established three celebrated congruences for the partition function \(p(n)\), namely,
\[
\begin{aligned}
p(5n+4)&\equiv 0\pmod{5},\\
p(7n+5)&\equiv 0\pmod{7},\\
p(11n+6)&\equiv 0\pmod{11}.
\end{aligned}
\]

Dyson \cite{dyson1944some} introduced the notion of the rank of a partition, defined as the largest part minus the number of parts. The rank provides a combinatorial interpretation of Ramanujan's congruences modulo \(5\) and \(7\). However, it does not yield a similar explanation for the congruence modulo \(11\). This motivated Dyson to suggest the existence of another partition statistic, which he called the crank. Later, Andrews and Garvan \cite{garvan1988dyson} gave a precise definition of the crank, providing a combinatorial explanation for the congruence modulo \(11\). The crank is defined as follows. Let $\omega(\lambda)$ denote the number of ones in $\lambda$, and let
$\mu(\lambda)$ denote the number of parts of $\lambda$ that are greater than
$\omega(\lambda)$. The crank of a partition
$\lambda=(\lambda_1,\ldots,\lambda_k)$ is defined by
\[
c(\lambda)=
\begin{cases}
\lambda_1, & \text{if } \omega(\lambda)=0,\\[4pt]
\mu(\lambda)-\omega(\lambda), & \text{if } \omega(\lambda)>0.
\end{cases}
\]

Grabner and Knopfmacher \cite{mexgrabner2006} first applied the concept of the minimal excludant to integer partitions, referring to it as the least gap, and investigated its generating function and asymptotic properties. Subsequently, Andrews and Newman \cite{andrews2019mex,andrewsnewman2020} adopted the terminology minimal excludant (mex) and studied its arithmetic properties including the connection with crank. For a partition $\pi$, the minimal excludant, denoted by $\text{mex}(\pi)$, is defined as the smallest positive integer that does not appear as a part of $\pi$. For example, if $\pi=(5,3,3,2,1)$, then mex$(\pi)=4$. For \(n\geq 0\), the sum of the minimal excludants over all partitions of (n) is defined by
\begin{align*}
    \sigma\text{mex}(n)
=\sum_{\pi\vdash n}\text{mex}(\pi).
\end{align*}
Using generating functions, Andrews and Newman established that \(\sigma\text{mex}(n)\) is equal to the number of partitions of $n$ into distinct parts with two colors, i.e., 
\begin{align}\label{sum1}
\sum_{n=0}^{\infty}\sigma\operatorname{mex}(n)q^n=(-q;q)_\infty^2.
\end{align}
Ballantine and Merca \cite{ballantine2019combinatorial} provided a purely combinatorial proof of (\ref{sum1}). They \cite{ballantinergap,ballantine2019combinatorial} introduced a generalization of the mex statistic, called the least $r-$gap, which is defined as the smallest positive integer that does not appear at least $r$ times as a part of a partition. Chakraborty and Ray \cite{ray2020chakraborty} studied the arithmetic density of sum of least $r-$gaps for $r=2$ and $3$.  Hopkins, Sellers, and Stanton \cite{hopkinscrankmex} studied the connections between Dyson's crank and the mex of integer partitions, establishing several identities relating these two partition statistics. Baruah et al. \cite{baruah2023refinement} refined the study of \(\sigma\text{mex}(n)\) by considering separately the sums of odd and even mex values, which they denoted by \(\sigma_o\text{mex}(n)\) and \(\sigma_e\text{mex}(n)\), respectively. They derived the generating functions for \(\sigma_o\text{mex}(n)\) and \(\sigma_e\text{mex}(n)\), as follows:
\begin{align*}
\sum_{n=0}^{\infty}\sigma\operatorname{mex}_o(n)q^n&= \frac{(-q;q)_\infty^2+(q;q)_\infty^2}{2},~~~~~~~~~ \text{ and }\\    \sum_{n=0}^{\infty}\sigma\operatorname{mex}_e(n)q^n&= \frac{(-q;q)_\infty^2-(q;q)_\infty^2}{2}.
\end{align*}

Also, they investigated the arithmetic properties of these two functions and established congruence results. In a related direction, Barman and Singh \cite{barmanmex} investigated the arithmetic properties of \(\sigma_o\text{mex}(n)\) and \(\sigma_e\text{mex}(n)\) and derived asymptotic formulae for these functions. 

The study of the mex statistic has also been extended to other classes of partitions. For example, Kaur \emph{et al.} \cite{kaur2022mex} studied the minimal excludant for partitions into distinct parts and investigated its generating function and asymptotic formula. Later Aricheta and Donato \cite{aricheta2024mex} extended the notion of minimal excludant of partitions to overpartitions. 

Lin and Liu \cite{linliu} introduced the minimal excludant for bipartitions. A bipartition of $n$ is a partition $\pi=(\pi_1,\pi_2)$, with $|\pi_1|+|\pi_2|=n$, having the generating function
\begin{align*}
\sum_{n=0}^{\infty}p_2(n)q^n=\frac{1}{(q;q)_\infty^2},
\end{align*}
where $p_2(n)$ denotes the number of bipartitions of $n$. For a bipartition \(\pi=(\pi_1,\pi_2)\), they defined the mex of $\pi$, denoted by $\text{mex}_2(\pi)$, as \(
\text{mex}_2(\pi)
=\min\{\text{mex}(\pi_1),\text{mex}(\pi_2)\},
\)
which is the smallest positive integer that does not occur simultaneously in both components of \(\pi\). For example, if \(\pi=((3,2,2,1),(4,2,1,1))\), then \(\text{mex}_2(\pi)=3\). They considered the sums of mex values over all bipartitions of \(n\), as well as the corresponding sums restricted to bipartitions with odd and even mex values, denoted by \(\sigma\operatorname{mex}_2(n)\), \(\sigma\operatorname{mex}_2^o(n)\), and \(\sigma\operatorname{mex}_2^e(n)\), respectively. They obtained the following generating functions:
\begin{align*}  \sum_{n=0}^{\infty}\sigma\operatorname{mex}_2(n)q^n
&=\frac{(q^4;q^4)_\infty^2}{(q;q)_\infty^2(q^2;q^2)_\infty},\\
\sum_{n=0}^{\infty}\sigma\operatorname{mex}_2^o(n)q^n
&=\frac{1}{2}\frac{1}{(q;q)_\infty^2}\left( \frac{(q^4;q^4)_\infty^2}{(q^2;q^2)_\infty}+(q^2;q^2)_\infty^3 \right),\\
\sum_{n=0}^{\infty}\sigma\operatorname{mex}_2^e(n)q^n
&=\frac{1}{2}\frac{1}{(q;q)_\infty^2}\left( \frac{(q^4;q^4)_\infty^2}{(q^2;q^2)_\infty}-(q^2;q^2)_\infty^3 \right).
\end{align*}
They also established several arithmetic properties of these functions and proposed conjectures concerning the divisibility properties of \(\sigma\text{mex}_2^o(n)\), one of which is stated as follows.
\begin{conj}\label{conj}
    For \(n \ge 0\),
\[
\sigma \text{mex}_{2}^{o}(an+b) \equiv 0 \pmod{2^k},
\]
where \((a,b,k)\in \{(10,2,2),(10,6,2),(14,2,2),(14,10,2),(14,12,2),(8,6,3),(8,7,4)\}.
\)
\end{conj}

\noindent Some of these were subsequently proved in \cite{linliu2}. In particular, they proved the congruences
\[
\sigma \text{mex}_{2}^{o}(an+b) \equiv 0 \pmod{2^k},
\]
where \((a,b,k)\in \{(10,2,2),(10,6,2),(8,6,3),(8,7,4)\}.
\)

In this paper, we prove this conjecture for the remaining case. Specifically, we will prove that:
\begin{theorem}\label{conjproof}
     For \(n \ge 0\),
\[
\sigma \text{mex}_{2}^{o}(an+b) \equiv 0 \pmod{4},
\]
where \((a,b)\in \{(14,2),(14,10),(14,12)\}.
\)
\end{theorem}
As an extension of this idea, we define the mex of an $\ell-$tuple partition $\pi$. An $\ell-$tuple partition of a positive integer $n$ is the partition $\pi=(\pi_1,\pi_2,\ldots,\pi_\ell)$, where $\pi_i$ are integer partitions such that $|\pi_1|+|\pi_2|+\cdots +|\pi_\ell|=n$. Let the number of $\ell-$tuple partitions of $n$ be denoted by $p_\ell(n)$. It has the generating function
\begin{align*}
\sum_{n=0}^{\infty}p_\ell(n)q^n=\frac{1}{(q;q)_\infty^\ell}.
\end{align*} 
We define the mex of an $\ell-$tuple partition $\pi$, which we denote by mex$_\ell(\pi)$, as the the smallest positive integer which does not belong to at least one of $\pi_i$, i.e.,
\begin{align*}   \text{mex}_\ell(\pi)=\min\left(\text{mex}(\pi_1),\text{mex}(\pi_2),\ldots, \text{mex}(\pi_\ell)\right).
\end{align*}
We denote the sum of mex of all the $\ell-$tuple partitions of $n$ as $\sigma$mex$_\ell(n)$. i.e.,
\[\sigma\text{mex}_\ell(n)=\sum_{\pi~\vdash n}\text{mex}_\ell(\pi).\]
Also, we define $\sigma$mex$_\ell^o(n)$ and $\sigma$mex$_\ell^e(n)$ to be the sum of odd mex and sum of even mex of all the $\ell-$tuple partitions of $n$, respectively.

We extend the congruences modulo $4$ given in Conjecture \ref{conj} to the $\ell-$tuple partitions, when $\ell$ is an arbitrary power of $2$.
\begin{theorem}\label{conj.extn}
    Let $\ell=2^u$, for some $u\geq 1$. Then for every \(n \ge 0\),
\[
\sigma \text{mex}_{\ell}^{o}(an+b) \equiv 0 \pmod{4},
\]
where \((a,b)\in \{(7\ell,\ell),(7\ell,5\ell),(7\ell,6\ell), (5\ell,\ell),(5\ell,3\ell)\}.
\)
\end{theorem}

We obtained some Ramanujan type congruences for these functions modulo an arbitrary prime $p$.
\begin{theorem}\label{theorem1}
    If $\ell\equiv 0\pmod{p},$ where $p$ is a prime, then 
\begin{align*}
    \sigma\text{mex}_\ell(pn+r)\equiv \sigma\text{mex}_\ell^o(pn+r)\equiv \sigma\text{mex}_\ell^e(pn+r)\equiv 0\pmod{p},
\end{align*}
for every $n\geq 0$ and every $r$, $1\leq r\leq p-1$.
\end{theorem}
Also, we prove that under some extra condition on $\ell$, these functions satisfies congruence on $5n+4$ modulo $5$.
\begin{theorem}\label{theorem2}
    If $\ell\equiv 0$ or $2\pmod{5}$, then for every $n\geq 0$,
 \begin{align*}  \sigma\text{mex}_\ell(5n+4)\equiv \sigma\text{mex}_\ell^o(5n+4)\equiv \sigma\text{mex}_\ell^e(5n+4)\equiv 0\pmod{5}.
\end{align*}   

\end{theorem}
In the following two theorems, we prove  that some of the congruences proved by Lin and Liu \cite{linliu2}, are also satisfied for certain values of $\ell$ other than $2$.
\begin{theorem}\label{theorem3}
    For all $n\geq 0$ and $\ell\equiv 0\pmod{8}$, 
    \begin{align*}
        \sigma\text{mex}_\ell^o(an+b)\equiv 0\pmod{2^k}
    \end{align*} for $(a,b,k)\in \{(8,6,3), (8,7,4)\}$.
\end{theorem}

\begin{theorem}\label{theorem4}
     For all $n\geq 0$, 
    \begin{align*}
        \sigma\text{mex}_4^o(an+b)\equiv 0\pmod{2^k}
    \end{align*} for $(a,b,k)\in \{(8,6,3), (8,7,4)\}$.
\end{theorem}

Now let $\text{mex}_\ell^o(n)$ (resp., $\text{mex}_\ell^e(n)$) denote the number of $\ell-$tuple partitions of $n$ with odd mex (resp., even mex). 

We prove that:
\begin{theorem}\label{theorem5}
  Let $\ell\geq 2$ be fixed. Then for $n\geq 1$, $\text{mex}_\ell^o(n)>\text{mex}_\ell^e(n)$.
\end{theorem}
We obtain some congruences for $\text{mex}_\ell^o(n)$ and $\text{mex}_\ell^e(n)$ in the next two theorems.
\begin{theorem}\label{theorem6}
      If $\ell\equiv 0\pmod{p},$ where $p$ is a prime, then 
\begin{align*} \text{mex}_\ell^o(pn+r)\equiv \text{mex}_\ell^e(pn+r)\equiv 0\pmod{p},
\end{align*}
for every $n\geq 0$ and every $r$, $1\leq r\leq p-1$.
\end{theorem}

\begin{theorem}\label{theorem7}
     If $\ell\equiv 0$ or $2\pmod{5}$, then for every $n\geq 0$,
 \begin{align*}  \text{mex}_\ell^o(5n+4)\equiv \text{mex}_\ell^e(5n+4)\equiv 0\pmod{5}.
\end{align*}   

\end{theorem}

The asymptotic behaviour of partition functions has been extensively studied in the literature. In their seminal work, Hardy and Ramanujan~\cite{ramanujan1918asymptotic} established the celebrated asymptotic formula for the ordinary partition function \(p(n)\), given by
\begin{align*}
    p(n) \sim \frac{1}{4\sqrt{3}\,n}\, \exp\!\left(2\pi\sqrt{\frac{n}{6}}\right),
    \qquad \text{as } n \to \infty.
\end{align*}
Grabner and Knopfmacher \cite{mexgrabner2006} established a Hardy–Ramanujan-type asymptotic formula for the sum of the minimal excludants of partitions, given by
\[
\sigma\text{mex}(n)\sim
\frac{1}{4\sqrt[4]{6}}n^{-\frac{3}{4}}
\exp\left(\pi\sqrt{\frac{2n}{3}}\right),
\qquad \text{as } n\to\infty.
\]
Barman and Singh \cite{barmanmex} derived the following Hardy–Ramanujan-type asymptotic formulas for \(\sigma_o\text{mex}(n)\) and \(\sigma_e\text{mex}(n)\):
\begin{align*}
    \sigma_o\text{mex}(n)\sim \sigma_e\text{mex}(n)\sim \frac{1}{8 \sqrt[4]{6n^3}}\exp\left( \pi \sqrt{\frac{2n}{3}} \right),\qquad \text{as } n \to \infty.
\end{align*}
In this article, we establish the following asymptotic formula for $\sigma\text{mex}_\ell(n)$.

\begin{theorem}\label{thm.asymp}
    As $n\to \infty$, 
    \begin{align*}
        \sigma\text{mex}_\ell(n)\sim \frac{\ell^{\frac{\ell-2}{4}}}{3^{\frac{\ell}{4}}2^{\frac{3\ell+6}{4}}n^{\frac{\ell+2}{4}}}\exp\left( \pi \sqrt{\frac{2\ell}{3}n} \right).
    \end{align*}
\end{theorem}
If we put $\ell=1$ in the above asymptotic formula, it will reduces to the Grabner-Knopfmacher asymptotic formula.

The remainder of this article is organized as follows. In Section \ref{prelims}, we recall some preliminaries that are needed for the proofs of our main results and derive the generating functions for the functions associated with the $\ell-$tuple partitions introduced in this paper. In Section \ref{sec.conj}, we establish Theorems \ref{conjproof} and \ref{conj.extn}. Section \ref{sec4} is devoted to the proofs of Theorems \ref{theorem1} and \ref{theorem2}, while Section \ref{sec5} contains the proofs of Theorem \ref{theorem3} and \ref{theorem4}. In Section \ref{sec6}, we prove Theorems \ref{theorem5}, \ref{theorem6}, and \ref{theorem7}. Finally, in Section \ref{secasymp}, we establish the asymptotic formula stated in Theorem \ref{thm.asymp}.
%%%%%%%%%%%%%%%%%%%%%%%%%%%%%%%%%%%%%%%%%%%%%%%%%%%%%%%%%%%%%%%%%%%%%%%%%%%%%%

\section{Preliminaries}\label{prelims}

We begin by recalling Ramanujan's general theta function $f(a,b)$, defined by
\begin{align*}
    f(a,b)=\sum_{n=-\infty}^{\infty}a^{\frac{n(n+1)}{2}}b^{\frac{n(n-1)}{2}},
\end{align*}
where $|ab|<1$. The Jacobi triple product identity \cite[$(1.3.11)$]{berndt2006number} gives the following infinite product representation:
\begin{align}\label{jacobi}
    f(a,b)=(-a;ab)_\infty(-b;ab)_\infty(ab;ab)_\infty.
\end{align}
Two important special cases of Ramanujan's general theta function are
\begin{align*}
    \varphi(q)=f(q,q)=\sum_{n=-\infty}^{\infty}q^{n^2},~~~\text{ and }~~~
    \psi(q)=f(q,q^3)=\sum_{n=0}^{\infty}q^{\frac{n(n+1)}{2}}.
\end{align*}
By Jacobi's triple product identity, these functions admit the product representations
\begin{align*}
\varphi(q)=(-q;q^2)_\infty^2(q^2;q^2)_\infty=\frac{(q^2;q^2)_\infty^5}{(q;q)_\infty^2 (q^4;q^4)_\infty^2},
\end{align*}
and
\begin{align*}
\psi(q)=\frac{(q^2;q^2)_\infty}{(q;q^2)_\infty}=\frac{(q^2;q^2)_\infty^2}{(q;q)_\infty}.
\end{align*}
Replacing $q$ with $-q$ in the expression for $\varphi(q)$ gives
\begin{align*}
    \varphi(-q)=\frac{(q;q)_\infty^2}{(q^2;q^2)_\infty}.
\end{align*}

Euler's Pentagonal Number Theorem \cite[(1.3.18)]{berndt2006number}, one of the fundamental results in partition theory, states that 
\begin{align}\label{pent}
    (q;q)_\infty=\sum_{n=-\infty}^\infty (-1)^n q^{\frac{n(3n+1)}{2}}=\sum_{n=-\infty}^\infty (-1)^n q^{\frac{n(3n-1)}{2}}.
\end{align}

Another important result is the Jacobi's identity \cite[(1.3.24)]{berndt2006number}, stated as follows:
\begin{align}\label{f1cube}
    (q;q)_\infty^3=\sum_{n=0}^\infty (-1)^n(2n+1) q^{\frac{n(n+1)}{2}}.
\end{align}

If $r_k(n)$ denote the number of representations of $n$ as a sum of $k$ squares, where representations with different orders and different signs are counted as distinct, then we have \cite[($1.2.5$)]{berndt2006number},
\begin{align*}
    \varphi(q)^k=\sum_{n=0}^{\infty}r_{k}(n)q^n.
\end{align*}
We use the following dissection formulas in the proofs of our main results:
 \begin{align}
\label{diss1}
       \frac{1}{(q;q)_\infty^4}&=\frac{(q^4;q^4)_\infty^{14}}{(q^2;q^2)_\infty^{14}(q^8;q^8)_\infty^4}+4q\frac{(q^4;q^4)_\infty^2(q^8;q^8)_\infty^4}{(q^2;q^2)_\infty^{10}},\\
  \label{diss2}      
       \frac{1}{(q;q)_\infty^2}&=\frac{(q^8;q^8)_\infty^5 }{(q^2;q^2)_\infty ^5 (q^{16};q^{16})_\infty^2}+2q \frac{(q^4;q^4)_\infty ^2  (q^{16};q^{16})_\infty^2}{(q^2;q^2)_\infty ^5 (q^{8};q^8)},
    \end{align}
which are the consequence of dissection formulas of Ramanujan \cite{ramanujan3}. By replacing $q$ by $-q$ in (\ref{diss2}), we get
\begin{align}\label{diss3}
    (q;q)_\infty^2=\frac{(q^2;q^2)_\infty (q^8;q^8)_\infty^5}{(q^4;q^4)_\infty ^2 (q^{16};q^{16})_\infty^2}-2q \frac{(q^2;q^2)_\infty (q^{16};q^{16})_\infty^2} {(q^8;q^8)_\infty }.
\end{align}

Throughout the paper we will use the congruence $(q^k;q^k)_\infty^{p^t}\equiv (q^{pk};q^{pk})_\infty^{p^{t-1}}\pmod{p^t}$ for any prime $p$ and positive integers $k$ and $t$. This congruence follows from the binomial theorem and will be used without further reference.

\subsection*{Generating Functions}

Define 
\begin{align*}
    L(z,q):=&\sum_{m=1}^{\infty}\left(\frac{z^mq^{\ell(1+2+\cdots+(m-1))}}{(q;q)_{m-1}^\ell}\cdot\frac{1}{(q^{m+1};q)_\infty^\ell}\cdot \frac{(1-q^{\ell m})}{(1-q^m)^\ell} \right)\\
    =& \sum_{m=1}^{\infty}\frac{z^m q^{\frac{\ell m(m-1)}{2}}(1-q^{\ell m})}{(q;q)_\infty^\ell}.
\end{align*}
Now 
\begin{align}
    \notag \sum_{n=0}^\infty \sigma\text{mex}_\ell(n)q^n&=\left.\frac{\partial L}{\partial z}\right|_{z=1}\\
  \notag  &=\sum_{m=1}^\infty \frac{m q^{\frac{\ell m(m-1)}{2}}(1-q^{\ell m})}{(q;q)_\infty^\ell}\\
  \notag  &=\frac{1}{(q;q)_\infty^\ell}\left( \sum_{m=0}^\infty (m+1)q^{\frac{\ell m(m+1)}{2}}-\sum_{m=0}^\infty m q^{\frac{\ell m(m+1)}{2}} \right)\\
  \notag &= \frac{1}{(q;q)_\infty^\ell} \sum_{m=0}^\infty q^{\frac{\ell m(m+1)}{2}}\\
  \notag &= \frac{1}{(q;q)_\infty^\ell} \psi(q^\ell)\\
  \label{gen1}&=\frac{(q^{2\ell};q^{2\ell})_\infty^2}{(q;q)_\infty^\ell (q^\ell;q^\ell)_\infty}.
\end{align}

Now, let
\begin{align*}
    M(z,q)=\frac{1}{(q;q)_\infty ^\ell}\sum_{m=0}^\infty z^{2m+1}q^{\ell m(2m+1)}(1-q^{\ell(2m+1)}).
\end{align*}
Then,
\begin{align}
     \notag \sum_{n=0}^\infty \sigma\text{mex}_\ell^o(n)q^n&=\left.\frac{\partial M}{\partial z}\right|_{z=1}\\
     \label{psgen1} &= \frac{1}{(q;q)_\infty ^\ell}\sum_{m=0}^\infty (2m+1)q^{\ell m(2m+1)}(1-q^{\ell(2m+1)})\\
     \notag &=\frac{1}{(q;q)_\infty ^\ell}\sum_{m=0}^\infty (2m+1)\left( q^{\frac{2\ell m(2m+1)}{2}}-q^{\frac{\ell (2m+1)(2m+2)}{2}} \right)\\
     \notag &= \frac{1}{(q;q)_\infty ^\ell}\sum_{m=0}^\infty (-1)^m c_m q^{\frac{\ell m (m+1)}{2}},
\end{align}
where $c_m=\begin{cases}
    m+1, &\text{ if $m$ even},\\
    m &\text{ if $m$ odd}.
\end{cases}$

\noindent Now since $(-1)^m c_m=\frac{1}{2}\left( (-1)^m(2m+1)+1 \right)$, for every $m$, we have
\begin{align}
    \notag  \sum_{n=0}^\infty \sigma\text{mex}_\ell^o(n)q^n&= \frac{1}{2(q;q)_\infty ^\ell}\left( \sum_{m=0}^\infty (-1)^m (2m+1)q^{\frac{\ell m(m+1)}{2}}+\sum_{m=0}^\infty  q^{\frac{\ell m(m+1)}{2}}\right)\\
    \label{gen2} &= \frac{1}{2(q;q)_\infty ^\ell}\left(  \frac{(q^{2\ell};q^{2\ell})_\infty^2}{ (q^\ell;q^\ell)_\infty} + (q^\ell;q^\ell)_\infty^3\right).
\end{align}
Also, 
\begin{align}    \notag \sum_{n=0}^\infty\sigma\text{mex}_\ell^e(n)q^n &= \sum_{n=0}^\infty \sigma\text{mex}_\ell(n)q^n- \sum_{n=0}^\infty \sigma\text{mex}_\ell^o(n)q^n\\
\label{gen3} &= \frac{1}{2(q;q)_\infty ^\ell}\left(  \frac{(q^{2\ell};q^{2\ell})_\infty^2}{ (q^\ell;q^\ell)_\infty} - (q^\ell;q^\ell)_\infty^3\right).
\end{align}

Next we derive the generating functions for $\text{mex}_\ell^o(n)$ and $\text{mex}_\ell^e(n)$. 
\begin{align}
    \notag \sum_{n=0}^\infty \text{mex}_\ell^o(n)q^n&=\sum_{m=0}^\infty \frac{q^{\frac{\ell (2m+1)2m}{2}}(1-q^{\ell(2m+1)})}{(q;q)_\infty^\ell}\\
  \notag  &=\frac{1}{(q;q)_\infty^\ell}\sum_{m=0}^\infty \left( q^{\frac{\ell(2m+1)2m}{2}}-q^{\frac{\ell(2m+1)(2m+2)}{2}} \right)\\
   \label{gen4} &= \frac{1}{(q;q)_\infty^\ell} \sum_{n=0}^\infty (-1)^n q^{\frac{\ell n(n+1)}{2}}.
\end{align}

Now
\begin{align}
    \notag \sum_{n=0}^\infty \text{mex}_\ell^e(n)q^n &=\frac{1}{(q;q)_\infty^\ell}-\frac{1}{(q;q)_\infty^\ell}\sum_{n=0}^\infty (-1)^n q^{\frac{\ell n(n+1)}{2}}\\
    \notag &=\frac{1}{(q;q)_\infty^\ell}\left( 1+ \sum_{n=0}^\infty (-1)^{n+1}q^{\frac{\ell n(n+1)}{2}} \right)\\
 \label{gen5}   &= \frac{1}{(q;q)_\infty^\ell}\sum_{n=1}^\infty (-1)^{n+1}q^{\frac{\ell n(n+1)}{2}}.
\end{align}

 Clearly, if we put $\ell=1$ and $\ell=2$ in the generating functions obtained above, it reduces to the generating functions corresponding to ordinary partitions and bipartitions, respectively.

%%%%%%%%%%%%%%%%%%%%%%%%%%%%%%%%%%%%%%%%%%%%%%%%%%%%%%%%%%%%%%%%%%%%%%%%%%%%%%%%%%%%%%%%%%%%%%
\section{Proofs of Theorems \ref{conjproof} and \ref{conj.extn}}\label{sec.conj}

\begin{proof}[Proof of Theorem \ref{conjproof}]
Lin and Liu \cite{linliu} proved that
\begin{align*}
    \sum_{n=0}^\infty \sigma\text{mex}^o_2(n)q^n=\frac{1}{(q;q)_\infty^2}\left( \sum_{m=0}^\infty (2m+1)q^{2m(2m+1)}-\sum_{m=0}^\infty (2m+1)q^{(2m+1)(2m+2)} \right),
\end{align*}
which by some calculations can written as
\begin{align}
   \notag  \sum_{n=0}^\infty \sigma\text{mex}^o_2(n)q^n&=\frac{1}{(q;q)_\infty^2}\sum_{m=-\infty}^\infty(2m+1)) q^{2m(2m+1)}\\
  \label{coeq1}   &\equiv \frac{1}{(q;q)_\infty^2}\sum_{m=-\infty}^\infty(-1)^m q^{2m(2m+1)}\pmod{4},
\end{align}
since $(2m+1)\equiv (-1)^m\pmod{4}$. Also, by using (\ref{jacobi}), we have
\begin{align*}
    \sum_{m=-\infty}^\infty(-1)^m q^{2m(2m+1)}&=f(-q^6,-q^2)\\
    &=(q^6;q^8)_\infty(q^2;q^8)_\infty(q^8;q^8)_\infty\\
    &=\frac{(q^2;q^2)_\infty(q^8;q^8)_\infty}{(q^4;q^4)_\infty}.
\end{align*}
Hence (\ref{coeq1}) can be written as
\begin{align*}
    \sum_{n=0}^\infty \sigma\text{mex}^o_2(n)q^n\equiv\frac{1}{(q;q)_\infty^2}\frac{(q^2;q^2)_\infty(q^8;q^8)_\infty}{(q^4;q^4)_\infty}\pmod{4},
    \end{align*}
    which by using binomial theorem becomes
    \begin{align}
  \notag  \sum_{n=0}^\infty \sigma\text{mex}^o_2(n)q^n&\equiv\frac{(q;q)_\infty^2}{(q^2;q^2)_\infty}\frac{(q^8;q^8)_\infty}{(q^4;q^4)_\infty}\pmod{4}\\
 \notag &=\varphi(-q)(-q^4;q^4)_\infty\\
\notag  &=(-q^4;q^4)_\infty\sum_{n=-\infty}^\infty(-1)^nq^{n^2}\\
 \label{coeq1e} &=(-q^4;q^4)_\infty\left( \sum_{\substack{n\in \mathbb{Z}\\ n \text{ even}}}^\infty(-1)^nq^{n^2}+\sum_{\substack{n\in \mathbb{Z}\\ n \text{ odd}}}^\infty(-1)^nq^{n^2} \right).
    \end{align}
    Since $n^2\equiv 0\pmod{4}$ only for even integers $n$, we get
    \begin{align}
        \notag \sum_{n=0}^\infty \sigma\text{mex}^o_2(4n)q^n&\equiv (-q;q)_\infty \sum_{n=-\infty}^\infty q^{n^2}\pmod{4}\\
    \notag    &= (-q;q)_\infty ~\varphi(q)\\
       \notag &=\frac{(q^2;q^2)_\infty}{(q;q)_\infty}\frac{(q^2;q^2)_\infty^5}{(q;q)_\infty^2 (q^4;q^4)_\infty^2}\\
      \label{coeq2}  &\equiv (q;q)_\infty \pmod{4}.
    \end{align}
    Applying (\ref{pent}), (\ref{coeq2}) becomes
    \begin{align}\label{coeq2e}
        \sum_{n=0}^\infty \sigma\text{mex}^o_2(4n)q^n&\equiv \sum_{n=-\infty}^\infty (-1)^n q^{\frac{n(3n+1)}{2}}\pmod{4}.
    \end{align}
    In order to prove 
    \[\sigma\text{mex}^o_2(14n+2)\equiv \sigma\text{mex}^o_2(14n+10)\equiv \sigma\text{mex}^o_2(14n+12)\equiv 0\pmod{4},\]
    it is enough to prove
    \begin{align*}
       &\sigma\text{mex}^o_2(28n+2)\equiv \sigma\text{mex}^o_2(28n+10)\equiv \sigma\text{mex}^o_2(28n+12)\equiv 0\pmod{4},\\
        &\sigma\text{mex}^o_2(28n+16)\equiv \sigma\text{mex}^o_2(28n+24)\equiv \sigma\text{mex}^o_2(28n+26)\equiv 0\pmod{4},
    \end{align*}
    which can also be written as
    \begin{equation}
\begin{gathered}
\begin{aligned}
&\sigma\text{mex}^o_2(4(7n)+2)
\equiv \sigma\text{mex}^o_2(4(7n+2)+2)
\equiv \sigma\text{mex}^o_2(4(7n+3))
\equiv 0\pmod{4},\\
&\sigma\text{mex}^o_2(4(7n+4))
\equiv \sigma\text{mex}^o_2(4(7n+6))
\equiv \sigma\text{mex}^o_2(4(7n+6)+2)
\equiv 0\pmod{4}.
\end{aligned}
\end{gathered}
\label{coeq3}
\end{equation}
    Using the fact that $n^2\equiv 0\text{ or }1 \pmod{4}$, from (\ref{coeq1e}), it follows that 
    \begin{align}\label{coeq4}
        \sigma\text{mex}^o_2(4n+2)\equiv 0\pmod{4},
    \end{align}
    which is also proved in \cite{linliu}. 
    By using (\ref{coeq4}), 
    \begin{align*}
        \sigma\text{mex}^o_2(4(7n)+2)
\equiv \sigma\text{mex}^o_2(4(7n+2)+2)\equiv\sigma\text{mex}^o_2(4(7n+6)+2)
\equiv 0\pmod{4}.
    \end{align*}
    We have 
    \begin{align*}
        \frac{n(3n+1)}{2}\equiv 0,1,2, \text{ or }5 \pmod{7}.
    \end{align*}
    Thus, the remaining congruences in (\ref{coeq3}) follows from (\ref{coeq2e}), which completes the proof.
\end{proof}

\begin{proof}[Proof of Theorem \ref{conj.extn}]
Theorem \ref{conjproof} is exactly the case when $u=1$. Assume that $\ell=2^u$ and $u\geq 2$. 
    From (\ref{psgen1}), we can write
    \begin{align}
     \notag \sum_{n=0}^\infty \sigma\text{mex}_\ell^o(n)q^n &=\frac{1}{(q;q)_\infty ^\ell}\sum_{m=0}^\infty (2m+1)\left( q^{\frac{2\ell m(2m+1)}{2}}-q^{\frac{\ell (2m+1)(2m+2)}{2}} \right)\\
    \notag &=\frac{1}{(q;q)_\infty ^\ell}\sum_{m=-\infty}^\infty(2m+1)q^{\ell m(2m+1)}\\
 \label{ext1}   & \equiv \frac{1}{(q;q)_\infty ^\ell}\sum_{m=-\infty}^\infty(-1)^m q^{\ell m(2m+1)}.
\end{align}
Since from (\ref{jacobi}) we have
\begin{align*}
    \sum_{m=-\infty}^\infty(-1)^m q^{\ell m(2m+1)}=f(-q^{3\ell},-q^{\ell})=\frac{(q^\ell;q^\ell)_\infty (q^{4\ell};q^{4\ell})_\infty}{(q^{2\ell};q^{2\ell})_\infty},
\end{align*}
the expression in (\ref{ext1}) becomes
\begin{align}
    \notag \sum_{n=0}^\infty \sigma\text{mex}_\ell^o(n)q^n &\equiv \frac{1}{(q;q)_\infty ^\ell}\frac{(q^\ell;q^\ell)_\infty (q^{4\ell};q^{4\ell})_\infty}{(q^{2\ell};q^{2\ell})_\infty}\pmod{4}\\
\notag    &= \frac{1}{\left((q;q)_\infty ^4\right)^{\frac{\ell}{4}}}\frac{(q^\ell;q^\ell)_\infty (q^{4\ell};q^{4\ell})_\infty}{(q^{2\ell};q^{2\ell})_\infty}\\
\label{extn2}    &\equiv \frac{1}{(q^2;q^2)_\infty ^{\frac{\ell}{2}}}\frac{(q^\ell;q^\ell)_\infty (q^{4\ell};q^{4\ell})_\infty}{(q^{2\ell};q^{2\ell})_\infty}\pmod{4}.
\end{align}
Comparing the even powers of $q$, we get
\begin{align*}
    \sum_{n=0}^\infty \sigma\text{mex}_\ell^o(2n)q^n &\equiv \frac{1}{(q;q)_\infty ^{\frac{\ell}{2}}}\frac{(q^{\frac{\ell}{2}};q^{\frac{\ell}{2}})_\infty (q^{2\ell};q^{2\ell})_\infty}{(q^{\ell};q^{\ell})_\infty}\pmod{4},
\end{align*}
from which we can write 
\begin{align*}
    \sigma\text{mex}_\ell^o(2n)\equiv \sigma\text{mex}_{\frac{\ell}{2}}^o(n)\pmod{4}.
\end{align*}
By repeating the above process, it is easy to find that
\begin{align}
    \label{extn3} \sigma\text{mex}_\ell^o\left(\frac{\ell}{2}n\right)\equiv \sigma\text{mex}_2^o(n)
\pmod{4}.
\end{align}
From Theorem \ref{conjproof}, we have 
\begin{align}\label{extn4}
    \sigma\text{mex}_2^o(14n+2)\equiv \sigma\text{mex}_2^o(14n+10)\equiv \sigma\text{mex}_2^o(14n+12)\equiv 0\pmod{4},
\end{align}
 and from \cite{linliu2}, we have 
 \begin{align}\label{extn5}
     \sigma\text{mex}_2^o(10n+2)\equiv \sigma\text{mex}_2^o(10n+6)\equiv 0\pmod{4}.
 \end{align}
 Using the congruences (\ref{extn4}) and (\ref{extn5}) along with (\ref{extn3}), we get the result.
\end{proof}

From (\ref{extn2}), we immediately obtain the following corollary.
\begin{corollary}
    Let $\ell=2^a$ for some $a\geq 2$. Then for every $n\geq 0$, 
    \[\sigma\text{mex}_\ell^o(2n+1)\equiv 0\pmod{4}.\]
    
\end{corollary}

\section{Proofs of Theorems \ref{theorem1} and \ref{theorem2}}\label{sec4}

\begin{proof}[Proof of Theorem \ref{theorem1}]
    Let $\ell=pk$ for some positive integer $k$. Then, from (\ref{gen1}), we can write
    \begin{align}
         \notag \sum_{n=0}^\infty \sigma\text{mex}_\ell(n)q^n&=\frac{(q^{2pk};q^{2pk})_\infty^2}{(q;q)_\infty^{pk} (q^{pk};q^{pk})_\infty}\\
      \label{for2}   &\equiv \frac{(q^{2pk};q^{2pk})_\infty^2}{(q^p;q^p)_\infty^{k} (q^{pk};q^{pk})_\infty}\pmod{p}.
    \end{align}
   If $p$ is an odd prime, from (\ref{gen2}), 
    \begin{align*}
         \notag  \sum_{n=0}^\infty \sigma\text{mex}_\ell^o(n)q^n&= \frac{1}{2(q;q)_\infty ^{pk}}\left(  \frac{(q^{2pk};q^{2pk})_\infty^2}{ (q^{pk};q^{pk})_\infty} + (q^{pk};q^{pk})_\infty^3\right)\\
         &\equiv \frac{1}{2(q^p;q^p)_\infty ^{k}}\left(  \frac{(q^{2pk};q^{2pk})_\infty^2}{ (q^{pk};q^{pk})_\infty} + (q^{pk};q^{pk})_\infty^3\right)\pmod{p},
    \end{align*}
    and from (\ref{gen3}),
    \begin{align*}      \sum_{n=0}^\infty\sigma\text{mex}_\ell^e(n)q^n &= \frac{1}{2(q;q)_\infty ^{pk}}\left(  \frac{(q^{2pk};q^{2pk})_\infty^2}{ (q^{pk};q^{pk})_\infty} - (q^{pk};q^{pk})_\infty^3\right)\\
    &\equiv \frac{1}{2(q^p;q^p)_\infty ^{k}}\left(  \frac{(q^{2pk};q^{2pk})_\infty^2}{ (q^{pk};q^{pk})_\infty} - (q^{pk};q^{pk})_\infty^3\right)\pmod{p}.
    \end{align*}
    By comparing the coefficients of $pn+r$, the results follows. If $p=2$, from (\ref{psgen1}), we have
    \begin{align*}
         \sum_{n=0}^\infty \sigma\text{mex}_\ell^o(n)q^n\equiv \frac{1}{(q^2;q^2)_\infty ^k}\sum_{m=0}^\infty (2m+1)q^{2k m(2m+1)}(1-q^{2k(2m+1)})\pmod{2}.
    \end{align*}
    Since $\sigma\text{mex}_\ell^e(n)=\sigma\text{mex}_\ell(n)-\sigma\text{mex}_\ell^o(n)$, using (\ref{for2}), the result is immediate. 

\end{proof}

\begin{proof}[Proof of Theorem \ref{theorem2}] The case where $\ell\equiv 0\pmod{5}$ follows from Theorem \ref{theorem1}. Now let $\ell=5k+2$, where $k$ is a nonnegative integer. Then from (\ref{gen1}),
\begin{align*}
    \sum_{n=0}^{\infty}\sigma\text{mex}_\ell(n)q^n&=\frac{(q^{2\ell};q^{2\ell})_\infty^2}{(q;q)_\infty^\ell (q^\ell;q^\ell)_\infty}\\
    &= \frac{\psi(q^\ell)}{(q;q)_\infty^\ell}\\
    &=\frac{1}{(q;q)_\infty^{5k+2}}\sum_{m=0}^\infty q^{\frac{\ell m(m+1)}{2}}\\
    &\equiv \frac{1}{(q^5;q^5)_\infty^k}\frac{1}{(q;q)_\infty^2}\sum_{m=0}^\infty q^{\frac{\ell m(m+1)}{2}} \pmod{5}\\
    &\equiv \frac{1}{(q^5;q^5)_\infty^k}\frac{(q;q)_\infty^3}{(q;q)_\infty^5}\sum_{m=0}^\infty q^{\frac{\ell m(m+1)}{2}} \pmod{5}\\
    &\equiv \frac{1}{(q^5;q^5)_\infty^{k+1}}\sum_{m=0}^\infty (-1)^m (2m+1)q^{\frac{m(m+1)}{2}}\sum_{m=0}^\infty q^{\frac{\ell m(m+1)}{2}} \pmod{5},
\end{align*}
where we used (\ref{f1cube}) in the last step. Since $\dfrac{m(m+1)}{2}\equiv 0,1, \text{ or } 3\pmod{5}$ and $\ell\equiv 2\pmod{5}$, the congruence $\dfrac{m(m+1)}{2}+\dfrac{\ell t(t+1)}{2}\equiv 4 \pmod{5}$ holds if and only if $\dfrac{m(m+1)}{2}\equiv\dfrac{ t(t+1)}{2}\equiv 3\pmod{5}$, which holds if and only if $m\equiv t\equiv 2\pmod{5}.$ In that case, $2m+1\equiv 0\pmod{5}.$   Hence $\sigma\text{mex}_\ell(5n+4)\equiv 0\pmod{5}.$ 

Now define 
\begin{align*}
   & A(q):= \sum_{n=0}^\infty\sigma\text{mex}_\ell(n)q^n = \sum_{n=0}^\infty \sigma\text{mex}_\ell^o(n)q^n+ \sum_{n=0}^\infty \sigma\text{mex}_\ell^e(n)q^n,~~~\text{ and }\\
    &B(q):= \sum_{n=0}^\infty \sigma\text{mex}_\ell^o(n)q^n- \sum_{n=0}^\infty \sigma\text{mex}_\ell^e(n)q^n.
\end{align*}
By (\ref{gen2}) and (\ref{gen3}), we have
\begin{align*}
   B(q)=\frac{(q^\ell;q^\ell)_\infty^3}{(q;q)_\infty^\ell}=:\sum_{n=0}^\infty b(n)q^n. 
\end{align*}
Since 
\begin{align*}
    \sum_{n=0}^\infty \sigma\text{mex}_\ell^o(n)q^n=\frac{A(q)+B(q)}{2},
\end{align*}
and \begin{align*}
    \sum_{n=0}^\infty \sigma\text{mex}_\ell^e(n)q^n=\frac{A(q)-B(q)}{2},
\end{align*}
to complete the proof of the theorem, it is enough to prove that $b(5n+4)\equiv 0\pmod{5}$. 
Now,
\begin{align*}
    \sum_{n=0}^\infty b(n)q^n&=\frac{(q^\ell;q^\ell)_\infty^3}{(q;q)_\infty^\ell}\\
    &\equiv\frac{(q^\ell;q^\ell)_\infty^3}{(q^5;q^5)_\infty^k(q;q)_\infty^{2}}\pmod{5}\\
    & \equiv \frac{(q;q)_\infty^3(q^\ell;q^\ell)_\infty^3}{(q^5;q^5)_\infty^{k+1}}\pmod{5}\\
    &=\frac{1}{(q^5;q^5)_\infty^{k+1}}\left( \sum_{m=0}^\infty (-1)^m (2m+1)q^{\frac{m(m+1)}{2}}\right) \left(\sum_{t=0}^\infty (-1)^t (2t+1)q^{\frac{\ell t(t+1)}{2}}\right),
\end{align*}
where the last step follows from (\ref{f1cube}). As in the previous case, $\dfrac{m(m+1)}{2}+\dfrac{\ell t(t+1)}{2}\equiv 4 \pmod{5}$ holds if and only if $m\equiv t\equiv 2\pmod{5}$, which implies $2m+1\equiv2t+1\equiv 0\pmod{5}$. Thus, $b(5n+4)\equiv 0\pmod{5}$.

\end{proof}

%%%%%%%%%%%%%%%%%%%%%%%%%%%%%%%%%%%%%%%%%%%%%%%%%%%%%%%%%%%%%%%%%%%%%%%%%%%%%%%%%%%%%%%%%%%%%

\section{Proofs of Theorem \ref{theorem3} and \ref{theorem4}}\label{sec5}

\begin{proof}[Proof of Theorem \ref{theorem3}]
From (\ref{psgen1}), we have
\begin{align}
    \notag \sum_{n=0}^\infty \sigma \text{mex}_\ell^o(n)q^n&=\frac{1}{(q;q)_\infty^\ell} \sum_{m=0}^\infty (2m+1)\left( q^{\ell m(2m+1)}-q^{\ell (2m+1)(m+1)} \right)\\
    \label{newgen1} &=\frac{1}{(q;q)_\infty^\ell}\sum_{m=-\infty}^\infty (2m+1)q^{\ell m(2m+1)}.
\end{align}
    Since $\ell\equiv 0\pmod{8}$, $\sum\limits_{m=-\infty}^\infty (2m+1)q^{\ell m(2m+1)}$ contains only the terms of the form $q^{8n}$. Thus it is enough to consider the term $\dfrac{1}{(q;q)_\infty^\ell}$. Let $\ell=8s$. Then,
    \begin{align}
        \notag \frac{1}{(q;q)_\infty^{8s}}&=\frac{(q;q)_\infty^{8s}}{(q;q)_\infty^{16s}}\\
        \notag &\equiv \frac{(q;q)_\infty^{8s}}{(q^2;q^2)_\infty^{8s}}\pmod{16}\\
    \label{t3eqn1}    &= \left( \frac{\varphi(-q)^4}{(q^2;q^2)_\infty^4} \right)^s\pmod{16}.
    \end{align}
    We have $\varphi(-q)^4=\sum\limits_{n=0}^\infty (-1)^n r_4(n)q^n$ and $r_4(n)=8\sum\limits_{\substack{d\mid n\\ 4\nmid d}}d$ for all $n\geq 1$ \cite[Theorem 3.3.1]{berndt2006number}.
    Let $$\varphi(-q)^4=E(q)+O(q);$$ where \[E(q)=\sum_{\substack{n\geq 0\\ n \text{ even}}}(-1)^n r_4(n)q^n ~~\text{ and }~~ O(q)=\sum_{\substack{n\geq 0\\ n \text{ odd}}}(-1)^n r_4(n)q^n.\]
    If $n$ is odd, we have $r_4(n)=8~\sigma(n)$, where $\sigma(n)=\sum\limits_{d\mid n}d$. Also $\sigma(n)$ is odd if and only if $n$ is a perfect square. Thus
    \[r_4(n)\equiv\begin{cases}
        8\pmod{16} &\text{if $n$ is a perfect square}\\
        0\pmod{16} &\text{otherwise}
    \end{cases}\]
    which implies that 
    \[O(q)\equiv 8\sum_{m=0}^\infty q^{(2m+1)^2}\pmod{16}.\]
    Also, we have \[E(q)\equiv 1\pmod{8}.\]
    Hence we can write (\ref{t3eqn1}) as
    \begin{align}
        \notag \frac{1}{(q;q)_\infty^{8s}}&\equiv \left( \frac{E(q)}{(q^2;q^2)_\infty^4}+\frac{8}{(q^2;q^2)_\infty^4}\sum_{m= 0}^\infty q^{(2m+1)^2} \right)^s\pmod{16}\\
        \label{t3eqn2} &\equiv \left( \frac{E(q)}{(q^2;q^2)_\infty^4} \right)^s +\frac{8s}{(q^8;q^8)_\infty^s}\sum_{m=0}^\infty q^{(2m+1)^2}\pmod{16}.
    \end{align}
    Since $\dfrac{E(q)}{(q^2;q^2)_\infty^4} $ have the terms containing only even powers of $q$, and since $(2m+1)^2\equiv 1\pmod{8}$, it follows from (\ref{t3eqn2}) that the coefficient of $q^{8n+7}$ in $\dfrac{1}{(q;q)_\infty^{8s}}$ is $0$ modulo $16$.
    Therefore $\sigma\text{mex}_\ell^o(8n+7)\equiv 0\pmod{16}$.

    Now let $\dfrac{1}{(q;q)_\infty^{8s}}:=\sum\limits_{n=0}^\infty a(n)q^n$. Then
    \begin{align}\label{t3eqn3}
        \sum\limits_{n=0}^\infty a(n)q^n\equiv \frac{1}{(q^2;q^2)_\infty^{4s}}\pmod{8}.
    \end{align}
    Using (\ref{diss1}) in (\ref{t3eqn3}), we obtain
    \begin{align}
        \notag \sum\limits_{n=0}^\infty a(n)q^n&\equiv \left( \frac{(q^8;q^8)_\infty^{14}}{(q^4;q^4)_\infty^{14}(q^{16};q^{16})_\infty^4}+4q^2~\frac{(q^8;q^8)_\infty^2 (q^{16};q^{16})_\infty^4}{(q^4;q^4)_\infty^{10}}  \right)^s\pmod{8}\\
      \label{t3eqn4}  &\equiv \left( \frac{(q^8;q^8)_\infty^{14}}{(q^4;q^4)_\infty^{14}(q^{16};q^{16})_\infty^4} \right)^s+4sq^2\left( \frac{(q^8;q^8)_\infty^{14}}{(q^4;q^4)_\infty^{14}(q^{16};q^{16})_\infty^4} \right)^{s-1}\frac{(q^8;q^8)_\infty^2 (q^{16};q^{16})_\infty^4}{(q^4;q^4)_\infty^{10}}\pmod{8}.
    \end{align}
 By extracting the terms containing $q^{4n+2}$ from (\ref{t3eqn4}), we get
 \begin{align}
  \notag   \sum_{n=0}^\infty a(4n+2)q^n&\equiv 4s \left( \frac{(q^2;q^2)_\infty^{14}}{(q;q)_\infty^{14}(q^4;q^4)_\infty^4} \right)^{s-1}\frac{(q^2;q^2)_\infty^2(q^4;q^4)_\infty^4}{(q;q)_\infty^{10}}\pmod{8}\\
  \label{t3eqn5}   &\equiv 4s \left( \frac{(q^2;q^2)_\infty^{14}}{(q^2;q^2)_\infty^7(q^4;q^4)_\infty^4} \right)^{s-1}\frac{(q^2;q^2)_\infty^2 (q^4;q^4)_\infty^4}{(q^2;q^2)_\infty^5}\pmod{8}.
 \end{align}
 Since there is no terms with odd powers of $q$ in (\ref{t3eqn5}), 
 \[a(8n+6)\equiv 0\pmod{8}.\]
 Hence from (\ref{newgen1}), we have 
 \[\sigma\text{mex}_\ell^o(8n+6)\equiv 0\pmod{8}.\]
\end{proof}

\begin{proof}[Proof of Theorem \ref{theorem4}]
    By substituting $\ell=4$ in (\ref{gen2}) and using (\ref{diss1}), we get
    \begin{align}\label{t4eqn1}
        \sum_{n=0}^\infty \sigma\text{mex}_4^o(n)q^n=\frac{1}{2}\left( \frac{(q^8;q^8)_\infty^2}{(q^4;q^4)_\infty}+ (q^4;q^4)_\infty^3 \right)\left( \frac{(q^4;q^4)_\infty^{14}}{(q^2;q^2)_\infty^{14}(q^8;q^8)_\infty^4}+4q \frac{(q^4;q^4)_\infty^2 (q^8;q^8)_\infty^4}{(q^2;q^2)_\infty^{10}} \right).
    \end{align}
    Now by collecting the terms containing $q^{2n+1}$ from both sides of (\ref{t4eqn1}), dividing by $q$ and replacing $q^2$ by $q$, we get
    \begin{align}
      \notag  \sum_{n=0}^\infty \sigma\text{mex}_4^o(2n+1)q^n&=2\left( \frac{(q^4;q^4)_\infty^2}{(q^2;q^2)_\infty}+(q^2;q^2)_\infty^3 \right)\frac{(q^2;q^2)_\infty^2(q^4;q^4)_\infty^4}{(q;q)_\infty^{10}}\\
    \label{t4eqn2}    &\equiv2\left( \frac{(q^4;q^4)_\infty^2}{(q^2;q^2)_\infty}+(q^2;q^2)_\infty^3 \right)\frac{(q^2;q^2)_\infty^2(q^4;q^4)_\infty^4}{(q^2;q^2)_\infty^4(q;q)_\infty^{2}}\pmod{16}.
    \end{align}
    Using (\ref{diss2}) in (\ref{t4eqn2}), we obtain
    \begin{align}
       \notag \sum_{n=0}^\infty \sigma\text{mex}_4^o(2n+1)q^n\equiv 2&\left( \frac{(q^4;q^4)_\infty^2}{(q^2;q^2)_\infty}+(q^2;q^2)_\infty^3 \right)\frac{(q^4;q^4)_\infty^4}{(q^2;q^2)_\infty^{2}}\\
       \label{t4eqn3}  &\times\left( \frac{(q^8;q^8)_\infty^5}{(q^2;q^2)_\infty^5 (q^{16};q^{16})_\infty^2}+2q\frac{(q^4;q^4)_\infty^2 (q^{16};q^{16})_\infty^2}{(q^2;q^2)_\infty^5(q^8;q^8)_\infty} \right)\pmod{16}.
    \end{align}
    Collecting the terms containing odd powers of $q$ from both sides of (\ref{t4eqn3}), we get
    \begin{align}
        \notag \sum_{n=0}^\infty \sigma\text{mex}_4^o(4n+3)q^n&\equiv 4\left( \frac{(q^2;q^2)_\infty^2}{(q;q)_\infty}+(q;q)_\infty^3 \right)\frac{(q^2;q^2)_\infty^4}{(q;q)_\infty^{2}}\left( \frac{(q^2;q^2)_\infty^2 (q^{8};q^{8})_\infty^2}{(q;q)_\infty^5(q^4;q^4)_\infty} \right)\pmod{16}\\
      \label{t4eqn4}  &\equiv 8 \frac{(q^2;q^2)_\infty^4 (q^8;q^8)_\infty^2}{(q^4;q^4)_\infty}\pmod{16}.
    \end{align}
    We can see that there is no terms in (\ref{t4eqn4}) with odd powers of $q$. Thus it follows that $\sigma\text{mex}_4^o(8n+7)\equiv 0\pmod{16}.$

   Now define $$\sum\limits_{n=0}^\infty \alpha(n)q^n:=\frac{1}{(q;q)_\infty^4}.$$ By substituting $\ell=4$ in (\ref{newgen1}), we obtain
    \begin{align}
     \notag   \sum_{n=0}^\infty \sigma\text{mex}_4^o(n)q^n&=\frac{1}{(q;q)_\infty^4}\sum_{m=-\infty}^\infty (2m+1)q^{4m(2m+1)}\\
   \label{t4eqn5}     &=\sum_{n=0}^\infty \sum_{m=-\infty}^\infty (2m+1)~\alpha(n-4m(2m+1))q^n.
    \end{align}
    From (\ref{t4eqn5}), we can write
    \begin{align}
     \label{t4eqn6}   \sigma\text{mex}_4^o(8n+6)=\sum_{m=-\infty}^\infty (2m+1)~\alpha(8n+6-4m(2m+1)).
    \end{align}
    Since $8n+6-4m(2m+1)$ is twice an odd number, it is enough to consider the behavior of $\alpha(2j)$ with odd $j$.
By using (\ref{diss1}), we have
\begin{align}
    \label{t4eqn7} \sum_{n=0}^\infty \alpha(n)q^n=\frac{(q^4;q^4)_\infty^{14}}{(q^2;q^2)_\infty^{14}(q^8;q^8)_\infty^4}+4q\frac{(q^4;q^4)_\infty^2 (q^8;q^8)_\infty^4}{(q^2;q^2)_\infty^{10}}.
\end{align}
Extracting the terms containing even powers of $q$ from both sides of (\ref{t4eqn7}), we get
\begin{align}
    \notag \sum_{n=0}^\infty \alpha(2n)q^n&= \frac{(q^2;q^2)_\infty^{14}}{(q;q)_\infty^{14}(q^4;q^4)_\infty^4}\\
   \label{t4eqn8} &\equiv \frac{(q^2;q^2)_\infty^6 (q;q)_\infty^2}{(q^4;q^4)_\infty^4}\pmod{16}.
\end{align}
Substituting (\ref{diss3}) in (\ref{t4eqn8}) and then by collecting odd powers of $q$, we have
\begin{align}
    \label{t4eqn9} \sum_{n=0}^\infty \alpha(2(2n+1))q^n &\equiv -2 \frac{(q;q)_\infty^7(q^8;q^8)_\infty^2}{(q^2;q^2)_\infty^4(q^4;q^4)_\infty}\pmod{16}\\
    &=-2 \sum_{i=0}^\infty c(i)q^i \pmod{16},
\end{align}
where $\sum\limits_{i=0}^\infty c(i)q^i =\dfrac{(q;q)_\infty^7(q^8;q^8)_\infty^2}{(q^2;q^2)_\infty^4(q^4;q^4)_\infty}$.
Thus, by using (\ref{t4eqn6}), we have
\begin{align}
    \notag \sigma\text{mex}_4^o(8n+6)&\equiv -2\sum_{m=-\infty}^\infty (2m+1)c(2n+1-m(2m+1))\pmod{16}\\
    \label{t4eqn10} &\equiv -2\sum_{m=-\infty}^\infty (-1)^mc(2n+1-m(2m+1))\pmod{8},
\end{align}
    since $2m+1\equiv (-1)^m\pmod{4}.$
We have
\begin{align*}
    \sum_{i=0}^\infty c(i)q^i\sum_{m=-\infty}^\infty (-1)^m q^{m(2m+1)}=\sum_{i=0}^\infty \sum_{m=-\infty}^\infty (-1)^m c(i-m(2m+1))q^i.
\end{align*}
Thus, modulo $8$, $\sigma\text{mex}_4^o(8n+6)$ is $-2$ times the coefficient of $q^{2n+1}$ in the series $\sum\limits_{i=0}^\infty c(i)q^i\sum\limits_{m=-\infty}^\infty (-1)^m q^{m(2m+1)}$.
By substituting $a=-q^3$ and $b=-q$ in (\ref{jacobi}), we get
\begin{align*}
    \sum_{n=-\infty}^\infty (-1)^nq^{n(2n+1)}=\frac{(q;q)_\infty(q^4;q^4)_\infty}{(q^2;q^2)_\infty}.
\end{align*}
Hence, 
\begin{align}
    \notag   \sum_{i=0}^\infty c(i)q^i\sum_{m=-\infty}^\infty (-1)^m q^{m(2m+1)}&=\frac{(q;q)_\infty^7 (q^8;q^8)_\infty^2}{(q^2;q^2)_\infty^4 (q^4;q^4)_\infty}\cdot \frac{(q;q)_\infty(q^4;q^4)_\infty}{(q^2;q^2)_\infty}\\
\label{t4eqn11}    &\equiv \frac{(q^2;q^2)_\infty^4 (q^8;q^8)_\infty^2}{(q^2;q^2)_\infty^5}\pmod{8}.
\end{align}
Since there are no terms in (\ref{t4eqn11}) containing odd powers of $q$, using (\ref{t4eqn10}), we get
\[\sigma\text{mex}_4^o(8n+6)\equiv 0\pmod{8}.\]

\end{proof}
%%%%%%%%%%%%%%%%%%%%%%%%%%%%%%%%%%%%%%%%%%%%%%%%%%%%%%%%%%%%%%%%%%%%%%%%%%%%%%%%%%%%%%%%%%%%%%
\section{Proofs of Theorems \ref{theorem5}, \ref{theorem6}, and \ref{theorem7}}\label{sec6}

\begin{proof}[Proof of Theorem \ref{theorem5}]
From (\ref{gen4}) and (\ref{gen5}), we have
\begin{align}
    \label{t5eqn1} \sum_{n=0}^\infty \left( \text{mex}_\ell^o(n)-\text{mex}_\ell^e(n) \right)q^n&=\frac{1}{(q;q)_\infty^\ell}\left( 2\sum_{n=1}^\infty (-1)^{n-1}q^{\frac{\ell n(n-1)}{2}}-1 \right).
\end{align}
Let $M_{\geq 0}$ (resp., $M_{<0}$) denote the number of partitions of $n$ with nonnegative (resp., negative crank). From \cite{andrewsnewman2020}, we have 
\begin{align*}
    \sum_{n=0}^{\infty}M_{\geq 0}(n)q^n=\frac{1}{(q;q)_\infty}\sum_{n=1}^\infty (-1)^{n-1}q^{\frac{n(n-1)}{2}}.
\end{align*}
Thus, we can write (\ref{t5eqn1}) as
    \begin{align}
     \notag   \sum_{n=0}^\infty \left( \text{mex}_\ell^o(n)-\text{mex}_\ell^e(n) \right)q^n&=\frac{1}{(q;q)_\infty^\ell}\left( 2(q^\ell;q^\ell)_\infty\sum_{n=0}^\infty M_{\geq 0}(n)q^{\ell n}-1 \right)\\
   \label{t5eqn2}     &=\frac{(q^\ell;q^\ell)_\infty}{(q;q)_\infty^\ell}\left( \sum_{n=0}^\infty \left( 2M_{\geq 0}(n)-p(n) \right)q^{\ell n} \right).
    \end{align}
We have the fact that $M_{\geq 0}(n)+M_{<0}(n)=p(n)$. From \cite{garvan1988dyson}, we have $M_{\geq 0}(n)-M_{<0}(n)= M_{= 0}(n)$, for all $n\geq 2$, where $M_{= 0}(n)$ denote the number of partitions of $n$ with crank zero. Thus, (\ref{t5eqn2}) becomes

    \begin{align}
        \notag  \sum_{n=0}^\infty \left( \text{mex}_\ell^o(n)-\text{mex}_\ell^e(n) \right)q^n&= \frac{(q^\ell;q^\ell)_\infty}{(q;q)_\infty^\ell}\left( \sum_{n=0}^\infty \left(M_{\geq 0}(n)-M_{<0}(n) \right)q^{\ell n} \right)\\
        \notag &=\frac{(q^\ell;q^\ell)_\infty}{(q;q)_\infty^\ell}\left( 1-q^\ell+ \sum_{n=2}^\infty\left(M_{\geq 0}(n)-M_{<0}(n) \right) q^{\ell n}\right)\\
       \label{t5eqn3} &=\frac{(q^\ell;q^\ell)_\infty}{(q;q)_\infty^\ell}\left( 1-q^\ell+ \sum_{n=2}^\infty M_{= 0}(n) q^{\ell n}\right).
    \end{align}
     Since $M_{=0}(n)\geq 0$, for $n\geq 2$, and for $\ell\geq 2$, the coefficients of the series $\dfrac{(q^\ell;q^\ell)_\infty}{(q;q)_\infty^\ell}$ and that of $\dfrac{(1-q^\ell)(q^\ell;q^\ell)_\infty}{(q;q)_\infty^\ell}$ are $\geq 1$, from (\ref{t5eqn3}), we can conclude that $\text{mex}_\ell^o(n)-\text{mex}_\ell^e(n)>0$.
\end{proof}

\begin{proof}[Proof of Theorem \ref{theorem6}]
  Since $\ell\equiv 0\pmod{p}$, from (\ref{gen4}) and (\ref{gen5}), it follows that modulo $p$, $\sum \limits_{n=0}^\infty \text{mex}_\ell^o(n)q^n$ and $\sum\limits_{n=0}^\infty \text{mex}_\ell^e(n)q^n$ are series involving the terms $q^{pn}$ only. Hence the proof.
\end{proof}

\begin{proof}[Proof of Theorem \ref{theorem7}]
The case when $\ell\equiv 0\pmod{5}$ follows from Theorem \ref{theorem6}. If $\ell=5k+2$ for some $k\geq 0$, from (\ref{gen4}) and (\ref{gen5}), we get
\begin{align*}
    \sum_{n=0}^\infty \text{mex}_\ell^o(n)q^n&\equiv\frac{1}{(q^5;q^5)_\infty^{k+1}}(q;q)_\infty^3 \sum_{n=0}^\infty (-1)^nq^{\frac{\ell n(n+1)}{2}}\pmod{5}, ~~~~~~~~~~~~\text{and}\\
     \sum_{n=0}^\infty \text{mex}_\ell^e(n)q^n&\equiv\frac{1}{(q^5;q^5)_\infty^{k+1}}(q;q)_\infty^3 \sum_{n=1}^\infty (-1)^{n+1}q^{\frac{\ell n(n+1)}{2}}\pmod{5}.
\end{align*}
    The remaining of the proof is similar to that of Theorem \ref{theorem2}.
\end{proof}

%%%%%%%%%%%%%%%%%%%%%%%%%%%%%%%%%%%%%%%%%%%%%%%%%%%%%%%%%%%%%%%%%%%%%%%%%%%%%%

\section{Proof of Theorem \ref{thm.asymp}}\label{secasymp}

Theorem \ref{thm.asymp} is established using Tauberian approach by Ingham~\cite{ingham1941tauberian}.

\noindent Consider the infinite product
$$f(\tau)=\prod_{n=1}^{\infty}(1-q^n)^{-a_n},$$
where \(q=e^{-\tau}\), with \(\operatorname{Re}(\tau)>0\) (equivalently, \(|q|<1\)), and \(a_n\) are nonnegative real numbers. Associated with this product, we define the Dirichlet series
\[
D(s)=\sum_{n=1}^{\infty}\frac{a_n}{n^s},
\qquad s=\sigma+it,
\]

which is assumed to converge for \(\sigma>\rho\), where \(\rho\) is a positive real number.

We further assume that \(D(s)\) admits an analytic continuation to the region \(\sigma\geq -C_0\), where \(0<C_0<1\), and is analytic throughout this region except for a simple pole at \(s=\rho\) with residue \(A\). Finally, we suppose that
\[
D(s)=O(|t|^{C_1})
\]

uniformly for \(\sigma\geq -C_0\) as \(|t|\to\infty\), where \(C_1\) is a fixed positive real constant.

\begin{lemma}[Lemma $6.1$, \cite{andrews1998theory}]\label{lem*}
    Under these assumptions (with $\tau=y+2\pi ix$),
    $$f(\tau)=\exp{[A\Gamma(\rho)\zeta(\rho+1)\tau^{-\rho}-D(0)\log{\tau}+D'(0)+O(y^{C_0})]}$$
    uniformly in $x$ as $y\to 0,$ provided $|\arg{\tau}|\leq \pi/4,~|x|\leq \dfrac{1}{2}.$
\end{lemma}

\begin{theorem}\label{ingham}(Ingham).
    Let $f(q)=\sum\limits_{n=0}^{\infty}a(n)q^n$ be a power series with weakly increasing nonnegative coefficients and radius of convergence equal to $1$. If there exists $\alpha>0,~\beta,~\gamma\in \mathbb{R}$ such that
    \begin{align*}
        f(e^{-t})\sim \beta t^{\gamma} \exp{\left(\frac{\alpha}{t}\right)}, ~~~~t\to 0^{+},
    \end{align*}
    then 
    \begin{align*}
        a(n)\sim \frac{\beta}{2\sqrt{\pi}}\frac{\alpha^{\frac{\gamma}{2}+\frac{1}{4}}}{n^{\frac{\gamma}{2}+\frac{3}{4}}}\exp{(2\sqrt{\alpha n})}, ~~~~ n\to \infty.
    \end{align*}
\end{theorem}

\begin{proof}[Proof of Theorem \ref{thm.asymp}]

We have from (\ref{gen1}) that 
\begin{align*}
       F(q):=  \sum_{n=0}^{\infty}\sigma\text{mex}_\ell(n)q^n&=\frac{(q^{2\ell};q^{2\ell})_\infty^2}{(q;q)_\infty^\ell (q^\ell;q^\ell)_\infty}.
\end{align*}
We now define  
\begin{align*}
    G_a(q):=\frac{1}{(q^a;q^a)_\infty}=\prod_{n=0}^\infty (1-q^{an+a})^{-1},
\end{align*}
and the Dirichlet series
\begin{align*}
    D_a(s):=\sum_{n=0}^\infty \frac{1}{(a+an)^s},
\end{align*}
and we can write $D_a(s)=\dfrac{1}{a^s}\zeta(s)$, where $\zeta(s)=\sum\limits_{n=1}^\infty \dfrac{1}{n^s}$ is the Riemann zeta function. By observing the Laurent series expansion of $\zeta(s)$, we can see that $D_a(s)$ has a simple pole at $s=1$ with residue $\dfrac{1}{a}$. Moreover, the properties of the Riemann zeta function give
\begin{align*}
    D_a(0)=\dfrac{-1}{2}, \text{ and the derivative at $0$, } D_a'(0)=\log \left( \sqrt{\frac{a}{2\pi}} \right).
\end{align*}
Thus Lemma \ref{lem*} implies that as $t\to 0^+$,

\begin{align*}
    G_a(e^{-t})\sim t^{\frac{1}{2}}\sqrt{\frac{a}{2\pi}}\exp{\left( \frac{\pi^2}{6at} \right)}.
\end{align*}
Hence 
\begin{align*}
    F(q)&=\frac{G_1(q)^{\ell}G_\ell(q)}{G_{2\ell}(q)^2}\\
    &\sim \frac{\left(t^{\frac{1}{2}}\sqrt{\frac{1}{2\pi}}\exp{\left( \frac{\pi^2}{6t} \right)}\right)^{\ell}\left(t^{\frac{1}{2}}\sqrt{\frac{\ell}{2\pi}}\exp{\left( \frac{\pi^2}{6\ell t} \right)} \right)}{\left( t^{\frac{1}{2}}\sqrt{\frac{2\ell}{2\pi}}\exp{\left( \frac{\pi^2}{12\ell t} \right)} \right)^{2}},
\end{align*}
which on simplification yields

\begin{align*}
    F(e^{-t})\sim \frac{t^{\frac{\ell-1}{2}}}{\sqrt{\ell}~2^{\frac{\ell+1}{2}} \pi^{\frac{\ell-1}{2}}}\exp{\left( \frac{\pi^2 \ell}{6t}\ \right)}.
\end{align*}
Consider the injective map $\Omega$ from the set of all $\ell-$tuple partitions of $n$ to the set of all $\ell-$tuple partitions of $n+1$, defined by
\[\Omega(\pi)=(\pi_1\cup\{1\},\pi_2,\ldots,\pi_\ell),\]
where $\pi=(\pi_1,\pi_2,\ldots,\pi_\ell)$. Now by observing that $\text{mex}_\ell(\pi)\leq \text{mex}_\ell(\Omega(\pi))$ for every partitions $\pi$ of $n$, it follows that $\sigma\text{mex}_\ell(n)\leq \sigma\text{mex}_\ell(n+1)$.
Now by applying Ingham's Theorem \ref{ingham} by taking $\alpha=  \dfrac{\pi^2\ell}{6},$ $\beta=\dfrac{1}{\sqrt{\ell}~2^{\frac{\ell+1}{2}} \pi^{\frac{\ell-1}{2}}}$, and $\gamma=\dfrac{\ell-1}{2}$, we obtain Theorem \ref{thm.asymp}.    
\end{proof}

%%%%%%%%%%%%%%%%%%%%%%%%%%%%%%%%%%%%%%%%%%%%%%%%%%%%%%%%%%%%%%%%%%%%%%%%%%%%%%%%%%%%%%%%

\bibliographystyle{plain}
\bibliography{mex.bib}

\end{document}